\pdfoutput=1
\documentclass[11pt,a4paper]{amsart}
\usepackage[T1]{fontenc}
\usepackage{lmodern}
\input{glyphtounicode}
\pdfinterwordspaceon
\usepackage[margin=1.15in]{geometry}
\usepackage{amssymb,graphicx,booktabs,multicol}
\usepackage[hidelinks,pdftitle={Lower bounds for four classical Ramsey numbers},pdfauthor={Leslie Kanthan, Mike Basios, Greg Lavender, Carl Ledbetter}]{hyperref}

\newtheorem{theorem}{Theorem}
\theoremstyle{remark}
\newtheorem{remark}{Remark}

\newcommand{\repo}{\url{https://github.com/turintech/ramsey-r5-10}}

\makeatletter
\@namedef{subjclassname@2020}{\textup{2020} Mathematics Subject Classification}
\makeatother

\title{Lower bounds for four classical Ramsey numbers}

\author{Leslie Kanthan}
\author{Mike Basios}
\address[L.~Kanthan and M.~Basios]{TurinTech AI, London, United Kingdom}

\author{Greg Lavender}
\address[G.~Lavender]{University of Cambridge, Cambridge, United Kingdom}

\author{Carl Ledbetter}
\address[C.~Ledbetter]{SimpleRose, St.~Louis, Missouri, United States}

\date{19 December 2026}

\begin{document}

\begin{abstract}
We give colourings of the edges of complete graphs in red and blue which show
that $R(4,15)\ge 164$, $R(5,10)\ge 150$, $R(7,13)\ge 516$ and
$R(10,12)\ge 862$.
For $R(5,10)$ this improves the lower bound of $149$ established by Exoo and
Tatarevic in 2015. The previous lower bounds for $R(4,15)$, $R(7,13)$ and
$R(10,12)$ were $163$, $513$ and $859$, respectively.
The colourings were found by computer search. Each is checked by at least two
independent programs, and all four are given as data files.
\end{abstract}

\maketitle

\section{Introduction}

The Ramsey number $R(s,t)$ is the least $n$ such that every colouring of the
edges of the complete graph $K_n$ in red and blue contains a red $K_s$ or a
blue $K_t$. A colouring of $K_n$ with neither gives $R(s,t)\ge n+1$. The known
values and bounds are collected in Radziszowski's dynamic survey~\cite{Rad}.
Many lower bounds have been raised recently by computer
search~\cite{Cre,GR,Liu,NRT,Rus} and by explicit constructions~\cite{Yu}, and
the public tracker Leaps in Bounds~\cite{LiB} keeps the current values with
their certificates.

\begin{theorem}\label{thm:main}
There are colourings of the edges of $K_{163}$, $K_{149}$, $K_{515}$ and
$K_{861}$ in red and blue with, respectively, no red $K_4$ and no blue
$K_{15}$, no red $K_5$ and no blue $K_{10}$, no red $K_7$ and no blue
$K_{13}$, and no red $K_{10}$ and no blue $K_{12}$. Hence
\[
R(4,15)\ge 164,\quad R(5,10)\ge 150,\quad R(7,13)\ge 516,\quad
R(10,12)\ge 862.
\]
\end{theorem}

Our colouring for $R(5,10)$ improves by one the lower bound of $149$
established eleven years earlier by Exoo and Tatarevic~\cite{ExT}.
Table~\ref{tab:summary} lists the four previous bounds and the dates.

\begin{table}[ht]
\centering
\caption{The four bounds. ``Found'' is the date of our search result.
``Posted'' is the date the colouring became public, as a certificate on
Leaps in Bounds~\cite{LiB} or in the repository \repo.}\label{tab:summary}
\small
\begin{tabular}{lllll}
\toprule
Number & Previous bound & New bound & Found & Posted \\
\midrule
$R(4,15)$ & $163$~\cite{GR} & $164$ & 11 Dec 2026 & 13 Dec 2026 \\
$R(5,10)$ & $149$~\cite{ExT} & $150$ & 4 Dec 2026 & 9 Dec 2026 \\
$R(7,13)$ & $513$~\cite{GR} & $516$ & 6 Dec 2026 & 13 Dec 2026 \\
$R(10,12)$ & $859$~\cite{Rus} & $862$ & 4 Dec 2026 & 13 Dec 2026 \\
\bottomrule
\end{tabular}
\end{table}

We found our colouring of $K_{149}$ on 4 December 2026. A manifest
containing the SHA-256 digest of \texttt{r5-10.txt} was timestamped by
FreeTSA that day at 19:49:04 UTC. DigiCert timestamped the file itself
on 9 December 2026 at 12:04:07 UTC. The repository \repo{} contains
both RFC~3161 tokens and the corresponding OpenTimestamps receipts.
The manifest also lists unpublished files and is available from the
authors on request.

To find the colourings, we combined Artemis, TurinTech AI's code
optimisation platform, with SimpleRose's solvers for combinatorial
optimisation. Artemis uses large language models and evolutionary search
to generate and test candidate programs. This note records the colourings and their
verification. The verification, described in
Section~\ref{sec:verification}, is the proof of Theorem~\ref{thm:main}.

All four colourings are included as ancillary files of this paper and are
described in Section~\ref{sec:files}. The colouring of $K_{149}$ is also
listed in full in Appendix~\ref{app:matrix}.

\section{The colourings}\label{sec:colouring}

In each colouring the vertices are labelled $0,1,\dots,n-1$ in the order of
the data file. Table~\ref{tab:props} gives the basic properties. The red
clique of size $s-1$ and the blue clique of size $t-1$ listed below for each
colouring show that its red and blue clique numbers are exactly $s-1$ and
$t-1$.

\begin{table}[ht]
\centering
\caption{Properties of the four colourings.}\label{tab:props}
\small
\begin{tabular}{lrrrll}
\toprule
Bound & $n$ & Red edges & Blue edges & Red degrees & Blue degrees \\
\midrule
$R(4,15)\ge 164$ & $163$ & $3856$ & $9347$ & $31$ to $52$ & $110$ to $131$ \\
$R(5,10)\ge 150$ & $149$ & $4281$ & $6745$ & $55$ to $60$ & $88$ to $93$ \\
$R(7,13)\ge 516$ & $515$ & $45\,109$ & $87\,246$ & $154$ to $242$ & $272$ to $360$ \\
$R(10,12)\ge 862$ & $861$ & $170\,213$ & $200\,017$ & $49$ to $438$ & $422$ to $811$ \\
\bottomrule
\end{tabular}
\end{table}

In $K_{149}$ the red degrees differ by at most five. In $K_{163}$ the
$17$ vertices of lowest red degree induce an $8$-regular red graph.
In $K_{515}$ each of the last $107$ vertices has $203$ or $204$ red
neighbours among the first $408$. In $K_{861}$ all $30\,108$ edges
between the $39$ vertices of red degree $49$ to $55$ and the $772$
of red degree $403$ to $417$ are blue.

Examples of cliques of the largest possible size in each colour:
\begin{itemize}
\item $K_{163}$: red $K_3$ $\{44,\allowbreak 77,\allowbreak 133\}$; blue $K_{14}$
$\{1,\allowbreak 8,\allowbreak 10,\allowbreak 32,\allowbreak 36,\allowbreak 40,\allowbreak 62,\allowbreak 64,\allowbreak 86,\allowbreak 88,\allowbreak 93,\allowbreak 98,\allowbreak 100,\allowbreak 115\}$.
\item $K_{149}$: red $K_4$ $\{0,\allowbreak 1,\allowbreak 8,\allowbreak 9\}$; blue $K_9$
$\{0,\allowbreak 2,\allowbreak 4,\allowbreak 21,\allowbreak 23,\allowbreak 40,\allowbreak 42,\allowbreak 77,\allowbreak 80\}$.
\item $K_{515}$: red $K_6$ $\{40,\allowbreak 54,\allowbreak 415,\allowbreak 439,\allowbreak 443,\allowbreak 447\}$; blue $K_{12}$
$\{27,\allowbreak 69,\allowbreak 84,\allowbreak 122,\allowbreak 150,\allowbreak 181,\allowbreak 272,\allowbreak 293,\allowbreak 298,\allowbreak 355,\allowbreak 384,\allowbreak 405\}$.
\item $K_{861}$: red $K_9$ $\{38,\allowbreak 47,\allowbreak 99,\allowbreak 278,\allowbreak 336,\allowbreak 546,\allowbreak 571,\allowbreak 840,\allowbreak 854\}$; blue
$K_{11}$ $\{176,\allowbreak 292,\allowbreak 299,\allowbreak 544,\allowbreak 546,\allowbreak 632,\allowbreak 669,\allowbreak 744,\allowbreak 766,\allowbreak 811,\allowbreak 816\}$.
\end{itemize}

For the colouring of $K_{163}$, a complete enumeration without pruning finds
$14\,486$ red triangles and $77\,798$ blue $K_{14}$, and no red $K_4$ or blue
$K_{15}$.

\subsection{\texorpdfstring{The colouring of $K_{149}$}{The colouring of K149}}

This colouring has $42\,565$ red $K_4$ and $314\,250$ blue $K_9$. The red
degree sequence consists of one vertex of degree $55$, $27$ of degree $56$,
$54$ of degree $57$, $44$ of degree $58$, $15$ of degree $59$ and $8$ of
degree $60$. The colouring has no colour-preserving automorphism other than the
identity. To see this, start with the partition of the vertices by red
degree and refine it repeatedly: two vertices stay in the same class only if
they have the same number of red neighbours in every class. The partition has
$6$ classes at the start, $148$ after one round and $149$ after two. A
colour-preserving permutation of the vertices maps each class to itself at
every round, so the only one is the identity.

\begin{figure}[ht]
\centering
\includegraphics[width=0.54\textwidth]{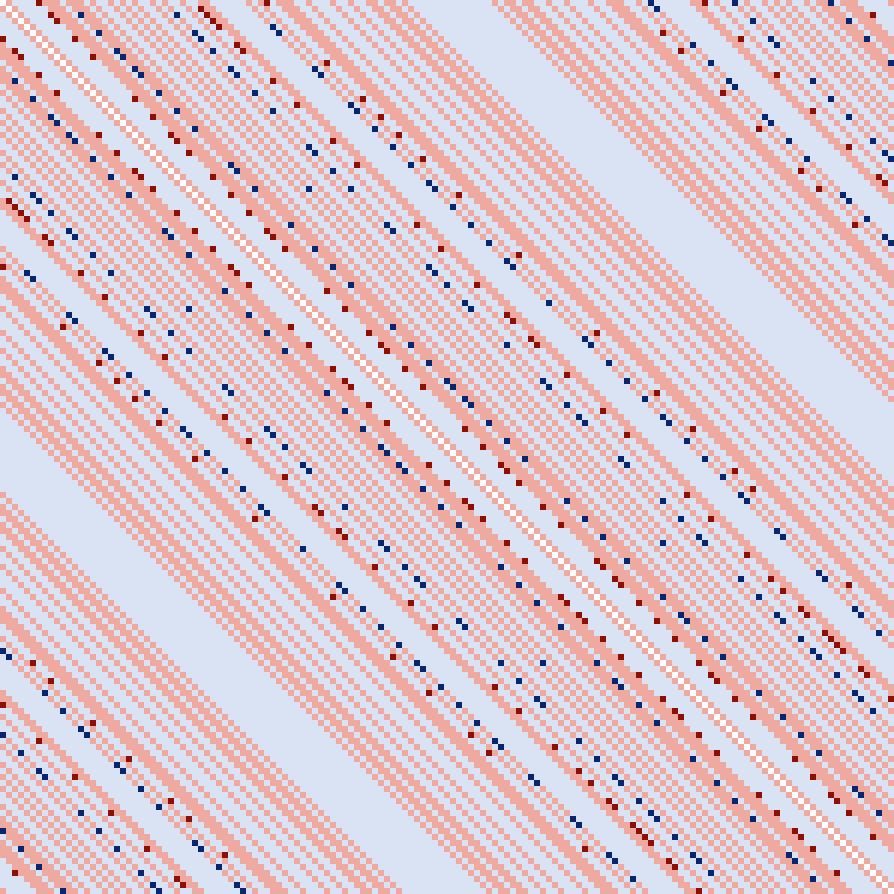}
\caption{Adjacency matrix of the colouring of $K_{149}$. Row and column $i$
correspond to vertex $i$. Light red and light blue cells are red and blue
edges that have the same colour in the circulant colouring $C$ of
Remark~\ref{rem:cyclic}. The dark cells mark the $262$ pairs on which the two
colourings differ: $111$ are red here (dark red) and $151$ are blue here (dark
blue).}\label{fig:matrix}
\end{figure}

\begin{remark}\label{rem:cyclic}
In the labelling used here the colouring of $K_{149}$ is close to a circulant
one. Call $\min(|i-j|,149-|i-j|)$ the distance of the pair $\{i,j\}$. For
$67$ of the $74$ distances, all $149$ pairs at that distance have the same
colour. The pairs at the remaining distances $6$, $11$, $20$, $27$, $32$,
$41$ and $44$ are of both colours. Let $C$ be the circulant colouring of
$K_{149}$ in which a pair is red exactly when its distance is one of the $29$
numbers $1$, $7$, $8$, $9$, $11$, $12$, $13$, $15$, $18$, $20$, $22$, $25$,
$27$, $30$, $33$, $34$, $41$, $43$, $46$, $47$, $48$, $51$, $55$, $58$, $61$,
$62$, $64$, $65$ and $67$. At every distance, $C$ has the colour that most
pairs at that distance have in our colouring. Our colouring differs from $C$
in $262$ pairs (Figure~\ref{fig:matrix}).

Exoo and Tatarevic obtained their colouring of $K_{148}$ from a circulant
colouring of $K_{149}$ with $149$ copies of $K_5$ in the first colour and no
$K_{10}$ in the second, by local search and the deletion of one
vertex~\cite[Section~3.3.1]{ExT}. The colouring $C$ has exactly $149$ red
$K_5$ and no blue $K_{10}$, and their colouring is close to it. Their data
file \texttt{g510.148} has $148$ rows of $148$ characters, where \texttt{0}
is the colour without $K_5$, which we call red, and \texttt{1} is the colour
without $K_{10}$. Number their vertices $0,\dots,147$ in the order of the
file and relabel vertex $i\ge 88$ as $i+1$. Their colouring then differs from
$C$ with vertex $88$ deleted in $289$ of the $10\,878$ pairs.

To compare the two colourings directly, relabel each vertex $v$ of ours as
$(34-v) \bmod 149$ and delete the vertex with new label $88$, which is our
vertex $95$. The resulting colouring of $K_{148}$ and the colouring of Exoo
and Tatarevic, relabelled as above, differ in $176$ of the $10\,878$ pairs.
\end{remark}

\section{Verification}\label{sec:verification}

Theorem~\ref{thm:main} is proved by checking that each colouring has no red
$K_s$ and no blue $K_t$ for its pair $(s,t)$. Each of these is a finite
computation. Table~\ref{tab:checkers} lists the programs we ran. In every
case at least two programs that share no code searched both colours in full
and found no forbidden clique.

\begin{table}[ht]
\centering
\caption{Programs run on the colourings. Every run reports no red $K_s$ and
no blue $K_t$. Times are wall-clock times. For $K_{163}$ and $K_{149}$ they
are for one core of an AMD Ryzen~9 9950X, except where noted; for $K_{515}$
and $K_{861}$ they are for $64$ threads of an AMD EPYC~7V13, and the two
times are for the red and the blue search.}\label{tab:checkers}
\small
\begin{tabular}{llll}
\toprule
Colouring & Program & Written by & Time \\
\midrule
$K_{163}$ & \texttt{verify.c} & authors & $0.4$ s \\
 & \texttt{verify\_ramsey.py} & authors & $5.9$ s \\
 & \texttt{enumerate.c} (no pruning) & authors & $21$ s \\
 & \texttt{checker\_bb.cpp}, $4$ threads & A.~Russell~\cite{RusC} & $0.04$ s \\
\midrule
$K_{149}$ & \texttt{verify.c} & authors & $0.02$ s \\
 & \texttt{verify\_ramsey.py} & authors & $0.5$ s \\
 & \texttt{enumerate.c} (no pruning) & authors & $0.2$ s \\
 & \texttt{properties.py} & authors & $7$ s \\
 & \texttt{check.c} & J.~A.~Liu~\cite{Liu} & $0.06$ s \\
 & \texttt{check\_kj.py} with \texttt{kcheck.c} & J.~A.~Liu~\cite{Liu} & $0.05$ s \\
 & \texttt{verify\_bounds.ipynb}, Ryzen~9 5900X & Google Research~\cite{GR} & $0.2$ s \\
\midrule
$K_{515}$ & \texttt{verify\_par.c} & authors & $<0.1$ s and $1533$ s \\
 & \texttt{checker\_bb.cpp} & A.~Russell~\cite{RusC} & $0.02$ s and $1800$ s \\
\midrule
$K_{861}$ & \texttt{verify\_par.c} & authors & $3.1$ s and $521$ s \\
 & \texttt{checker\_bb.cpp} & A.~Russell~\cite{RusC} & $2.9$ s and $779$ s \\
\bottomrule
\end{tabular}
\end{table}

Our programs are as follows. \texttt{verify\_ramsey.py} uses only the Python
standard library and searches each colour for a clique of the forbidden size
by branch and bound. \texttt{verify.c} was written separately; it reads the
red graph in graph6 format~\cite{g6} and performs the same kind of search
with bitsets. \texttt{verify\_par.c} is a parallel version of the same search
for the two large colourings; it reads the colouring as a matrix in the text
format of Section~\ref{sec:files}, which \texttt{g6\_to\_txt.py} in the
repository writes from a graph6 file. \texttt{enumerate.c} uses no bounding at all:
it lists every red clique of size at most $s$ and every blue clique of size
at most $t$ in increasing vertex order and counts them by size.
\texttt{properties.py} computes the properties of the colouring of $K_{149}$
given in Section~\ref{sec:colouring}; along the way it counts every red $K_4$
and blue $K_9$ and checks that none of them extends to a red $K_5$ or a blue
$K_{10}$.

The other programs share no code with ours. \texttt{checker\_bb.cpp} is the
exact branch and bound checker of A.~Russell, at the commit cited, run in its
exhaustive mode without symmetry assumptions. For $K_{515}$ its blue search
visited $331\,840\,756\,290$ nodes and for $K_{861}$ its blue search visited
$195\,488\,077\,862$ nodes. The two checkers of J.~A.~Liu and the notebook of
Google Research were run unchanged on the colouring of $K_{149}$, after
converting it to their input formats.

The programs of the authors and all four colourings are in the repository
\repo, with the commands, the program versions, the full output for $K_{149}$
and the output of our three programs for $K_{163}$. For \texttt{verify\_par.c}
the repository holds both the version used for the timed runs on $K_{515}$ and
$K_{861}$, as \texttt{verify\_par-as-run.c}, and a later version that fixes
an OpenMP data-sharing clause; the two give the same output and node counts on
$K_{149}$ and $K_{163}$. We used GCC~14.2.0 and Python~3.12.3 for $K_{149}$
and $K_{163}$ (Python~3.8.10 and igraph~0.11.8 for the notebook of Google
Research), and GCC~12.4.0 for $K_{515}$ and $K_{861}$.

\section{Data files}\label{sec:files}

The ancillary files of this paper hold the four colourings. Each
\texttt{.g6} file holds the red graph in graph6 format~\cite{g6}; an edge is
red if it is an edge of this graph and blue otherwise. The file
\texttt{r5-10.txt} holds the colouring of $K_{149}$ as a header line followed
by $149$ rows of $149$ characters, where character $j$ of row $i$ is
\texttt{1} if the edge $\{i,j\}$ is red, \texttt{2} if it is blue and
\texttt{0} if $i=j$. The SHA-256 digests are:

\medskip
{\footnotesize
\begin{tabular}{@{}ll@{}}
\texttt{r4-15.g6} & \texttt{193c7fc184dd3e69aaceca44e2ccda03697448eb09a118ee2c423dcd7f819c5c} \\
\texttt{r5-10.g6} & \texttt{d566b5e9483fdc602e3b27f2de27d81324fdd7f25849c554dfad55cfae5974e8} \\
\texttt{r5-10.txt} & \texttt{2b258cc8976d10b72fa89a22943cc6b66549429dbb6b8aa1e5742c1e62a1a312} \\
\texttt{r7-13.g6} & \texttt{ef8722cb8b549c0f8363db3ab242c6912f72befef8a01677d9a631afccd47b23} \\
\texttt{r10-12.g6} & \texttt{dd6abc691f5940ae73a6b3bad25a19af53063700f7dd9896db997c25b849915c} \\
\end{tabular}
}
\medskip

{\sloppy The \texttt{.g6} files of $K_{163}$, $K_{515}$ and $K_{861}$ are identical to
the certificates \texttt{ramsey-4-15-lower-164}, \texttt{ramsey-7-13-lower-516}
and \texttt{ramsey-10-12-lower-862} on Leaps in Bounds~\cite{LiB}. The four colourings are also archived on
Zenodo, \url{https://doi.org/10.5281/zenodo.25417645}.\par}

\appendix
\section{\texorpdfstring{The adjacency matrix of the colouring of $K_{149}$}{The adjacency matrix of the colouring of K149}}\label{app:matrix}

Row $i$ below encodes the red neighbours of vertex $i$. Write the $38$
hexadecimal digits as $152$ bits, most significant bit first, and number the
bits $0,1,\dots,151$ from the left. For $j\le 148$, bit $j$ is $1$ if the edge
$\{i,j\}$ is red and $0$ if it is blue or $j=i$. The last three bits are $0$.

\medskip
{\scriptsize
\begin{multicols}{2}
\noindent
\makebox[2.2em][r]{\texttt{0}}\texttt{~~43dd2a52605b9126d0002d9227201d0952ce08}\\
\makebox[2.2em][r]{\texttt{1}}\texttt{~~a0ee95297029c893680016c913900c94a97700}\\
\makebox[2.2em][r]{\texttt{2}}\texttt{~~50f34a90b814e449b4000b6489ca064a54bbc0}\\
\makebox[2.2em][r]{\texttt{3}}\texttt{~~287ba54a5c0a7224da0005b244e503212a59c0}\\
\makebox[2.2em][r]{\texttt{4}}\texttt{~~141dd2a52e0139126d0002d922728192952ee0}\\
\makebox[2.2em][r]{\texttt{5}}\texttt{~~0a0e695213009c893680016c913b40c94a9770}\\
\makebox[2.2em][r]{\texttt{6}}\texttt{~~850f74a909814e449b4000b6489ca074254b38}\\
\makebox[2.2em][r]{\texttt{7}}\texttt{~~8283ba54a5c0a7224da0005b244e403212a5d8}\\
\makebox[2.2em][r]{\texttt{8}}\texttt{~~e141cd2a42e0539126d0002d922768192952e8}\\
\makebox[2.2em][r]{\texttt{9}}\texttt{~~f0a1e695293029c893680016c913940c94a970}\\
\makebox[2.2em][r]{\texttt{10}}\texttt{~~7050774a949816e449b4000b6489c8064a54b0}\\
\makebox[2.2em][r]{\texttt{11}}\texttt{~~b82839a5484c027224da0005b244e503252a58}\\
\makebox[2.2em][r]{\texttt{12}}\texttt{~~de141cd2a4260139126d0002d9227281d29528}\\
\makebox[2.2em][r]{\texttt{13}}\texttt{~~ce0a0ee95297029c893680016c913900c84a90}\\
\makebox[2.2em][r]{\texttt{14}}\texttt{~~77050774a949814e449b4000b6489c8064a548}\\
\makebox[2.2em][r]{\texttt{15}}\texttt{~~bbc2839a5484c0a7224da0005b244ed03252a0}\\
\makebox[2.2em][r]{\texttt{16}}\texttt{~~59c143dd2a52605b9126d0002d922728190950}\\
\makebox[2.2em][r]{\texttt{17}}\texttt{~~2ee0a0ee95297009c893680016c913940c94a8}\\
\makebox[2.2em][r]{\texttt{18}}\texttt{~~977050734a909804e449b4000b6489ca074a50}\\
\makebox[2.2em][r]{\texttt{19}}\texttt{~~4b38287ba54a4c0b7224da0005b244e4032128}\\
\makebox[2.2em][r]{\texttt{20}}\texttt{~~a59c141dd2a5260539126d0002d92272019290}\\
\makebox[2.2em][r]{\texttt{21}}\texttt{~~52ee0a0e695293009c893680016c913b40c948}\\
\makebox[2.2em][r]{\texttt{22}}\texttt{~~a967850f74a949816e449b4000b6489ca064a0}\\
\makebox[2.2em][r]{\texttt{23}}\texttt{~~54b38287ba54a5c0a7224da0005b244e403210}\\
\makebox[2.2em][r]{\texttt{24}}\texttt{~~2a5dc141dd2a4260139126d0002d9227281d28}\\
\makebox[2.2em][r]{\texttt{25}}\texttt{~~952ef0a1ee95213029c893680016c913940c80}\\
\makebox[2.2em][r]{\texttt{26}}\texttt{~~4a967050774a949816e449b4000b6489c80640}\\
\makebox[2.2em][r]{\texttt{27}}\texttt{~~a54bb82839a54a5c027224da0005b244e50320}\\
\makebox[2.2em][r]{\texttt{28}}\texttt{~~52a5de141cd2a4260539126d0002d922768190}\\
\makebox[2.2em][r]{\texttt{29}}\texttt{~~0952cf0a1ee95293029c893680016c913940e8}\\
\makebox[2.2em][r]{\texttt{30}}\texttt{~~94a977050774a949804e449b4000b6489ca070}\\
\makebox[2.2em][r]{\texttt{31}}\texttt{~~4a54bbc2839a4484c027224da0005b244ed030}\\
\makebox[2.2em][r]{\texttt{32}}\texttt{~~212a59c143dd2a52605b9126d0002d92272018}\\
\makebox[2.2em][r]{\texttt{33}}\texttt{~~d0952ee0a0ee95293029c893680016c9139008}\\
\makebox[2.2em][r]{\texttt{34}}\texttt{~~e94a977050774a949804e449b4000b6489ca00}\\
\makebox[2.2em][r]{\texttt{35}}\texttt{~~74254bbc287ba54a4c0a7224da0005b244e500}\\
\makebox[2.2em][r]{\texttt{36}}\texttt{~~3a52a5dc141dd2a5260539126d0002d9227200}\\
\makebox[2.2em][r]{\texttt{37}}\texttt{~~192952ee0a0e695217009c893680016c913b40}\\
\makebox[2.2em][r]{\texttt{38}}\texttt{~~0c84a967850f74a909814e449b4000b6489ca0}\\
\makebox[2.2em][r]{\texttt{39}}\texttt{~~074254b38287ba54a4c0a7224da0005b244e40}\\
\makebox[2.2em][r]{\texttt{40}}\texttt{~~03a52a5dc141dd2a5260139126d0002d922720}\\
\makebox[2.2em][r]{\texttt{41}}\texttt{~~8192952ef0a1e695297029c893680016c91390}\\
\makebox[2.2em][r]{\texttt{42}}\texttt{~~40c84a967050774a949816e449b4000b6489c8}\\
\makebox[2.2em][r]{\texttt{43}}\texttt{~~a064a54bb8283ba54a4c027224da0005b244e0}\\
\makebox[2.2em][r]{\texttt{44}}\texttt{~~d03252a5de141cd2a4260139126d0002d92270}\\
\makebox[2.2em][r]{\texttt{45}}\texttt{~~201d0952ef0a0ee95213029c893680016c9138}\\
\makebox[2.2em][r]{\texttt{46}}\texttt{~~900c94a977050774a949814e449b4000b64898}\\
\makebox[2.2em][r]{\texttt{47}}\texttt{~~ca064a54bbc2839a5485c0a7224da0005b2448}\\
\makebox[2.2em][r]{\texttt{48}}\texttt{~~e503252a59c143dd2a5260539126d0002d9220}\\
\makebox[2.2em][r]{\texttt{49}}\texttt{~~7281d2952ee0a0ee95293029c893680016c910}\\
\makebox[2.2em][r]{\texttt{50}}\texttt{~~3940c94a977050774a909804e449b4000b6488}\\
\makebox[2.2em][r]{\texttt{51}}\texttt{~~9ca064244bb8287ba5484c0a7224da0005b240}\\
\makebox[2.2em][r]{\texttt{52}}\texttt{~~4e403212a59c141dd2a52e0539126d0002d920}\\
\makebox[2.2em][r]{\texttt{53}}\texttt{~~2720192952ee0a0ee95297029c893680016c90}\\
\makebox[2.2em][r]{\texttt{54}}\texttt{~~13b40c94a977850734a949814e449b4000b648}\\
\makebox[2.2em][r]{\texttt{55}}\texttt{~~89ca074254b38287ba54a4c0b7224da0005b20}\\
\makebox[2.2em][r]{\texttt{56}}\texttt{~~44e503252a5dc141dd2a52e0139126d0002d90}\\
\makebox[2.2em][r]{\texttt{57}}\texttt{~~22728192952ef0a1e695217009c893680016c8}\\
\makebox[2.2em][r]{\texttt{58}}\texttt{~~913900c84a967050f74a949814e449b4000b60}\\
\makebox[2.2em][r]{\texttt{59}}\texttt{~~489c8074a54bb8283ba54a4c0a7224da0005b0}\\
\makebox[2.2em][r]{\texttt{60}}\texttt{~~244ed03252a5dc141cd2a5260139126d0002d8}\\
\makebox[2.2em][r]{\texttt{61}}\texttt{~~922728192952ef0a1ee95293029c8936800168}\\
\makebox[2.2em][r]{\texttt{62}}\texttt{~~c913900c94a977050774a94b814e449b4000b0}\\
\makebox[2.2em][r]{\texttt{63}}\texttt{~~6489da064a54bbc2839a5484c027224da00058}\\
\makebox[2.2em][r]{\texttt{64}}\texttt{~~b244e503212a5de143cd2a4260539126d00028}\\
\makebox[2.2em][r]{\texttt{65}}\texttt{~~d922720190952ce0a0ee9529302dc893680010}\\
\makebox[2.2em][r]{\texttt{66}}\texttt{~~6c913b40c94a977050734a949804e449b40008}\\
\makebox[2.2em][r]{\texttt{67}}\texttt{~~b6489ca064a54bbc2839a5484c0a7224da0000}\\
\makebox[2.2em][r]{\texttt{68}}\texttt{~~5b244e403252a59c141dd2a52e0539126d0000}\\
\makebox[2.2em][r]{\texttt{69}}\texttt{~~2d9227281d2952ee0a0ee95213009c89368000}\\
\makebox[2.2em][r]{\texttt{70}}\texttt{~~16c913b40c94a977850734a909804e449b4000}\\
\makebox[2.2em][r]{\texttt{71}}\texttt{~~0b6489c8064254b38287ba54a4c0b7224da000}\\
\makebox[2.2em][r]{\texttt{72}}\texttt{~~05b244e403212a5dc141dd2a52e0539126d000}\\
\makebox[2.2em][r]{\texttt{73}}\texttt{~~02d9227281d2952ee0a0e695293009c8936800}\\
\makebox[2.2em][r]{\texttt{74}}\texttt{~~016c913940c84a967050f74a949814e449b400}\\
\makebox[2.2em][r]{\texttt{75}}\texttt{~~00b6489c8064a54b38283ba54a4c0a7224da00}\\
\makebox[2.2em][r]{\texttt{76}}\texttt{~~005b244ed03252a5dc141cd2a4260139126d00}\\
\makebox[2.2em][r]{\texttt{77}}\texttt{~~002d922728190952cf0a1ee95213029c893680}\\
\makebox[2.2em][r]{\texttt{78}}\texttt{~~0016c913900c84a967050f74a949816e449b40}\\
\makebox[2.2em][r]{\texttt{79}}\texttt{~~000b6489ca074a54bb8283ba54a4c027224da0}\\
\makebox[2.2em][r]{\texttt{80}}\texttt{~~0005b244e503252a5de143dd2a5260539126d0}\\
\makebox[2.2em][r]{\texttt{81}}\texttt{~~0002d922720192952ce0a0ee9529302dc89368}\\
\makebox[2.2em][r]{\texttt{82}}\texttt{~~80016c913940c94a977050774a94b804e449b0}\\
\makebox[2.2em][r]{\texttt{83}}\texttt{~~4000b6489ca064a54bbc2839a5484c027224d8}\\
\makebox[2.2em][r]{\texttt{84}}\texttt{~~a0005b244e403a12a59e143dd2a52605391268}\\
\makebox[2.2em][r]{\texttt{85}}\texttt{~~d0002d9227201d2952ee0a0ee95293029c8930}\\
\makebox[2.2em][r]{\texttt{86}}\texttt{~~680016c913b40c94a977850734a90b814e4498}\\
\makebox[2.2em][r]{\texttt{87}}\texttt{~~b4000b6489ca064a54b38287ba54a4c0a72248}\\
\makebox[2.2em][r]{\texttt{88}}\texttt{~~da0005b244e503a52a5dc141dd2a5260139120}\\
\makebox[2.2em][r]{\texttt{89}}\texttt{~~6d0002d9227281d2952ee0a0e695213009c890}\\
\makebox[2.2em][r]{\texttt{90}}\texttt{~~3680016c913940c84a9778507748909814e448}\\
\makebox[2.2em][r]{\texttt{91}}\texttt{~~9b4000b6489c8064254bb8283ba54a4c0a7220}\\
\makebox[2.2em][r]{\texttt{92}}\texttt{~~4da0005b244e503252a5dc141dd2a52e053910}\\
\makebox[2.2em][r]{\texttt{93}}\texttt{~~26d0002d922728192952ef0a1e695293029c88}\\
\makebox[2.2em][r]{\texttt{94}}\texttt{~~93680016c913940e84a967050f74a949814e40}\\
\makebox[2.2em][r]{\texttt{95}}\texttt{~~49b4000b6489ca064a54bb8283ba54a4c02720}\\
\makebox[2.2em][r]{\texttt{96}}\texttt{~~24da0005b244e503212a5dc143dd2a42e01390}\\
\makebox[2.2em][r]{\texttt{97}}\texttt{~~126d0002d922720190952ce0a1ee9529302dc8}\\
\makebox[2.2em][r]{\texttt{98}}\texttt{~~893680016c913900c94a977050774a94b814e0}\\
\makebox[2.2em][r]{\texttt{99}}\texttt{~~449b4000b6489da064a54bbc2839a5484c0a70}\\
\makebox[2.2em][r]{\texttt{100}}\texttt{~~224da0005b244e503a52a59e143dd2a5260538}\\
\makebox[2.2em][r]{\texttt{101}}\texttt{~~9126d0002d922720192952ee0a0ee952970098}\\
\makebox[2.2em][r]{\texttt{102}}\texttt{~~c893680016c913940c94a977850734a90b8048}\\
\makebox[2.2em][r]{\texttt{103}}\texttt{~~e449b4000b6489ca064254bbc2879a5484c0a0}\\
\makebox[2.2em][r]{\texttt{104}}\texttt{~~7224da0005b244e403a12a59c141dd2a526050}\\
\makebox[2.2em][r]{\texttt{105}}\texttt{~~39126d0002d922728192952ee0a0ee95297008}\\
\makebox[2.2em][r]{\texttt{106}}\texttt{~~9c893680016c913940c94a977850f34a90b810}\\
\makebox[2.2em][r]{\texttt{107}}\texttt{~~4e449b4000b6489c8064a54bb8283ba54a5c08}\\
\makebox[2.2em][r]{\texttt{108}}\texttt{~~27224da0005b244e503252a5dc141dd2a42e00}\\
\makebox[2.2em][r]{\texttt{109}}\texttt{~~139126d0002d922768192952ef0a0e69521300}\\
\makebox[2.2em][r]{\texttt{110}}\texttt{~~2dc893680016c913900c848967050f74a94980}\\
\makebox[2.2em][r]{\texttt{111}}\texttt{~~14e449b4000b6489c8064a54bb8283ba54a5c0}\\
\makebox[2.2em][r]{\texttt{112}}\texttt{~~0a7224da0005b244e503252a5de143dd2a42e0}\\
\makebox[2.2em][r]{\texttt{113}}\texttt{~~05b9126d0002d922728190952ce0a1ee952930}\\
\makebox[2.2em][r]{\texttt{114}}\texttt{~~029c893680016c913900e94a967050774a9498}\\
\makebox[2.2em][r]{\texttt{115}}\texttt{~~804e449b4000b6489da064a54bb82839a54848}\\
\makebox[2.2em][r]{\texttt{116}}\texttt{~~c0a7224da0005b244e503212a5de143dd2a428}\\
\makebox[2.2em][r]{\texttt{117}}\texttt{~~e0539126d0002d922720190952ce0a0ee95290}\\
\makebox[2.2em][r]{\texttt{118}}\texttt{~~3009c893680016c913940e94a977850774a908}\\
\makebox[2.2em][r]{\texttt{119}}\texttt{~~9814e449b4000b6489ca064a54bbc2879a54a0}\\
\makebox[2.2em][r]{\texttt{120}}\texttt{~~4c0b7224da0005b244e403252a59c141dd2a50}\\
\makebox[2.2em][r]{\texttt{121}}\texttt{~~260139126d0002d922728192952ee0a0ee9528}\\
\makebox[2.2em][r]{\texttt{122}}\texttt{~~13009c893680016c913b40c94a977850734a90}\\
\makebox[2.2em][r]{\texttt{123}}\texttt{~~4b814e449b4000b6489c8064254bb8283ba548}\\
\makebox[2.2em][r]{\texttt{124}}\texttt{~~a4c0a7224da0005b244e403a52a5dc141dd2a0}\\
\makebox[2.2em][r]{\texttt{125}}\texttt{~~4260539126d0002d922768192952ef0a0e6950}\\
\makebox[2.2em][r]{\texttt{126}}\texttt{~~29302dc893680016c913940c84a967050f74a8}\\
\makebox[2.2em][r]{\texttt{127}}\texttt{~~949804e449b4000b6489ca064a54bb8283ba50}\\
\makebox[2.2em][r]{\texttt{128}}\texttt{~~484c027224da0005b244e503a52a5dc141dd28}\\
\makebox[2.2em][r]{\texttt{129}}\texttt{~~a42e0539126d0002d922720190952ee0a1ee90}\\
\makebox[2.2em][r]{\texttt{130}}\texttt{~~5293029c893680016c913900e84a9670507748}\\
\makebox[2.2em][r]{\texttt{131}}\texttt{~~a949804e449b4000b6489ca064a54bb82839a0}\\
\makebox[2.2em][r]{\texttt{132}}\texttt{~~54a4c0a7224da0005b244e503252a5de143cd0}\\
\makebox[2.2em][r]{\texttt{133}}\texttt{~~2a52605b9126d0002d9227281d0952ce0a1ee8}\\
\makebox[2.2em][r]{\texttt{134}}\texttt{~~95293009c893680016c913940e94a977050770}\\
\makebox[2.2em][r]{\texttt{135}}\texttt{~~4a90b814e449b4000b6489ca064254bbc28798}\\
\makebox[2.2em][r]{\texttt{136}}\texttt{~~a54a4c0b7224da0005b244e403212a59c141d8}\\
\makebox[2.2em][r]{\texttt{137}}\texttt{~~d2a5260539126d0002d9227201d2952ee0a0e8}\\
\makebox[2.2em][r]{\texttt{138}}\texttt{~~695213029c893680016c913940e94a97785070}\\
\makebox[2.2em][r]{\texttt{139}}\texttt{~~74a949814e449b4000b6489ca074254bbc2878}\\
\makebox[2.2em][r]{\texttt{140}}\texttt{~~ba54a4c027224da0005b244e503a52a5dc1418}\\
\makebox[2.2em][r]{\texttt{141}}\texttt{~~cd2a42e0139126d0002d922768192952ef0a08}\\
\makebox[2.2em][r]{\texttt{142}}\texttt{~~ee9529302dc893680016c913900c84a9670500}\\
\makebox[2.2em][r]{\texttt{143}}\texttt{~~774a949814e449b4000b6489c8074254b38280}\\
\makebox[2.2em][r]{\texttt{144}}\texttt{~~39a54a4c027224da0005b244e503a52a5dc140}\\
\makebox[2.2em][r]{\texttt{145}}\texttt{~~3dd2a4260539126d0002d922728190952ef0a0}\\
\makebox[2.2em][r]{\texttt{146}}\texttt{~~0ee95297029c893680016c913900c94a967050}\\
\makebox[2.2em][r]{\texttt{147}}\texttt{~~0774a90b804e449b4000b6489ca064a54bb828}\\
\makebox[2.2em][r]{\texttt{148}}\texttt{~~839a5484c027224da0005b244e503a52a5dc10}

\end{multicols}
}

\end{document}